\documentclass[11pt]{article}
\usepackage[T1]{fontenc}
\usepackage{lmodern,microtype,amsmath,amssymb,amsthm,mathtools}
\usepackage[letterpaper,margin=1in]{geometry}
\usepackage{parskip}
\newtheoremstyle{spacedplain}
  {\parskip}     
  {\parskip}     
  {\itshape}     
  {}             
  {\bfseries}    
  {.}            
  { }            
  {}             

\theoremstyle{spacedplain}
\newtheorem{theorem}{Theorem}
\newtheorem{lemma}[theorem]{Lemma}

\usepackage{authblk}
\usepackage{xcolor}

\usepackage[hidelinks]{hyperref}
\hypersetup{pdftitle={A quartic lower bound for the Hilbert number}}

\newcommand{\R}{\mathbb R}
\newcommand{\HH}{\mathcal H}
\newcommand{\cH}{\mathcal H}
\newcommand{\ii}{\mathrm i}

\title{A quartic lower bound for the Hilbert number}

\author{Erik Lundberg}
\date{}

\begin{document}
\maketitle
\begin{abstract}
\noindent We use complex analytic methods to construct, 
for each integer $m\ge2$, a real planar polynomial vector field of
degree at most $12m$ with at least $m^4$ nested hyperbolic limit cycles surrounding
its only equilibrium. In particular, the Hilbert number satisfies
$\liminf_{n\to\infty}\HH(n)/n^4\ge 12^{-4}$. 
\end{abstract}

\section{Introduction}

The second part of Hilbert's sixteenth problem asks how many limit cycles
a planar polynomial vector field of given degree can have and how they can
be arranged \cite[Problem~16]{Hilbert}. Let $\HH(n)$ denote the supremum
of the numbers of limit cycles of real planar polynomial vector fields of
total degree at most $n$. Christopher and Lloyd obtained a lower bound of
order $n^2\log n$ by a recursive construction that replicates existing limit
cycles in four quadrants and creates further cycles near new centers
\cite{CL}. Itenberg and Shustin adapted Viro's gluing method to vector
fields and improved the leading coefficient in the bound for all large $n$
\cite[Thm.~2.1]{IS}. In a recent preprint, Qin and Sun present a lower
bound of order $n^2(\log n)^2$ by choosing one perturbation that creates
cycles simultaneously on many period annuli of a Hamiltonian with a
grid of centers \cite[Thm.~1.1 and Cor.~1.2]{QS}. 

For a single nest, the interiors of the limit cycles are ordered by inclusion. 
Otrokov constructed degree-$n$ polynomial vector fields
with $\tfrac12 n^2+O(n)$ nested limit cycles \cite[\S~3, Thm.~4]{Otrokov}.
Ilyashenko showed that, for perturbations
of Hamiltonian systems, quadratically many ovals can be prescribed
in advance \cite[Cor.~2]{Ilyashenko1969}. More precisely, in any
period annulus of a real ultra-Morse Hamiltonian of degree $n+1$,
one may prescribe $n(n+1)/2-1$ regular ovals and choose a polynomial
perturbation of degree at most $n$ with a limit cycle arbitrarily
close to each prescribed oval \cite[Cor.~7.1]{IlyashenkoSurvey}.
De Maesschalck and Torregrosa constructed at least $(n-1)^2/2$ limit
cycles in a single nest around the only equilibrium. Their
unperturbed orbits are circles, and the motion slows near an algebraic
curve, giving the perturbation more time to act there
\cite[Thm.~1 and Eq.~(3)]{DT}. 
Gasull, Prohens and Torregrosa used the Poisson kernel to evaluate the Melnikov integral for a circular center whose angular speed vanishes
at finitely many prescribed points in the plane \cite{GPT}. Here we choose
the speed so that, as the energy varies, the point of evaluation repeatedly
crosses the nodal lines of a harmonic polynomial whose sign determines that of the Melnikov function.
We obtain a single nest of limit cycles with cubic growth on a circular
period annulus (Theorem \ref{thm:cubic} below) and a nest with quartic growth (Theorem \ref{thm:quartic} below) on a certain highly distorted period annulus (obtained by shearing the circular ovals by a polynomial map).

Following the perturbative approach of the studies above, we seek limit
cycles that bifurcate from a family of closed orbits. Arnold asked how
many such limit cycles can arise when the unperturbed system is integrable and
both the polynomial vector field and its polynomial perturbation have
degree at most $n$ \cite[Problem~\mbox{1989-17}]{ArnoldProblems}. Consider the system
\begin{equation}\label{eq:system}
 \begin{cases}
  \dot x=-V(x,y)H_y(x,y)+\varepsilon P(x,y),\\
  \dot y=\phantom{-}V(x,y)H_x(x,y)+\varepsilon Q(x,y).
 \end{cases}
\end{equation}
Here $H,V,P,Q\in\R[x,y]$ and $V>0$. The unperturbed field is integrable, using the reciprocal of $V$ as an integrating factor (see also \cite[\S~3.3]{Yakovenko2005});
in the time
variable defined by $d\hat t=V\,dt$, the system is near-Hamiltonian, with Hamiltonian part $(-H_y,H_x)$ and perturbation
$\varepsilon(P/V,Q/V)$.
Physically, the inverse integrating
factor $V$ scales the speed along each regular oval of $H$. 

On a compact period annulus let $\Gamma_s$ denote the oval $H=s$, oriented
by the unperturbed flow. In our examples $H$ increases outward, so this
orientation is counterclockwise. Use the energy $s$ as a coordinate on
a transverse section. The Poincar\'e first return map $\Pi_\varepsilon(s)$
records the energy at the next crossing. Since $\dot H=\varepsilon(H_xP+H_yQ)$
and the unperturbed time element is $dt=d\ell/(V|\nabla H|)$, integration
over one full turn gives the first Melnikov integral
\begin{equation}\label{eq:melnikov}
 \Pi_\varepsilon(s)-s=\varepsilon M(s)+O_{C^1}(\varepsilon^2),
 \qquad M(s)=\oint_{\Gamma_s}\frac{P\,dy-Q\,dx}{V}.
\end{equation}
If $M$ has simple zeros at $s_1,\ldots,s_N$, then for all sufficiently
small $\varepsilon>0$ there is a hyperbolic limit cycle near each oval
$\Gamma_{s_j}$ \cite[Part~II, Chap.~2]{CLT}.

Consider the case when the Hamiltonian is given by $H=(x^2+y^2)/2$ and the perturbation
$(P,Q)=(x,y)U$ is a scalar function times the radial vector $(x,y)$.
Writing $z=x+\ii y=\sqrt{2s}\,e^{\ii\theta}$ on $\Gamma_s$, we have
$x\,dy-y\,dx=2s\,d\theta$. Thus, the Melnikov function in \eqref{eq:melnikov} reduces to  the angular mean of $U/V$ on the circle of energy $s$
\begin{equation}\label{eq:mean}
 M(s)=4\pi s\,\frac{1}{2\pi}\int_0^{2\pi}
 \frac{U(\sqrt{2s}\,e^{\ii\theta})}
      {V(\sqrt{2s}\,e^{\ii\theta})}\,d\theta.
\end{equation}

Let us illustrate this with two examples: a simple example followed by a more interesting example.

\paragraph{Example 1 (radial perturbation).}
Take $H(x,y)=(x^2+y^2)/2$ and $V=1$, so that the unperturbed orbits $\Gamma_s=\{H=s\}$ are circular with angular speed one and period
$2\pi$. Fix $m\ge1$ and take
\[
 (P,Q)=(x,y)T_m(s-2),
\]
where $T_m$ is the Chebyshev polynomial satisfying
$T_m(\cos\alpha)=\cos(m\alpha)$. In this case, the scalar factor
$U(\sqrt{2s} e^{i \theta}) = T_m(s-2)$ is constant along each circle $\Gamma_s$, so \eqref{eq:mean} gives
\[
 M(s)=4\pi s\,T_m(s-2).
\]
As $s$ runs from $1$ to $3$, $s-2$ runs from $-1$ to $1$, so $M$
has $m$ simple zeros in $1<s<3$.

In this example the corresponding circles are themselves limit cycles
for every $\varepsilon>0$. The perturbation vanishes on each of these
circles. Between them, the sign of $T_m(s-2)$ determines whether the
perturbation points outward or inward. Since this sign changes at each
zero, the circles are alternately attracting and repelling.

Our next example further illustrates the Poincar\'e--Melnikov method while serving as a reference point for the complex analytic approach used later. We take the same choice of $H$ as in the previous example so that the unperturbed orbits are circles.  We again take the perturbation of the form $(P,Q) = (x,y) U$ of a scalar function times the normal vector, but instead of a radial Chebyshev polynomial, the scalar $U$ will be taken to be a homogeneous harmonic polynomial.
Another important difference from the previous example is that we will take the speed factor $V$ nonconstant, which has the effect of giving more weight to the perturbation along the slowed portion of the orbit.  More precisely, the factor $1/V$ appears as a weight in the Melnikov integral. The homogeneous harmonic $U$ is sinusoidal along the energy levels and hence has angular average zero.  The trick here is to choose $1/V$ so that the resulting weighted average of $U$ becomes a Poisson integral that evaluates $U$ at its pole. We choose $V$ so that, as the energy varies,
the Poisson pole giving the point of evaluation repeatedly crosses the nodal lines
of the harmonic polynomial $U$.

\paragraph{Example 2 (a speed factor $V$ that leads to a Poisson integral with moving pole).}
Let $H(x,y)=(x^2+y^2)/2$ and $(P,Q) = (x,y)U$.
Fix $m\ge1$, and take the homogeneous harmonic polynomial
$U=\Re(z^k)$ of degree $k=4m$.  This choice of degree matches that of the speed factor $V$ chosen below.
Write $z=x+\ii y$ and let $r=\sqrt{2s}$ be the
radius of $\Gamma_s$, so that $z=r e^{\ii\theta}$ on this oval. Recall from \eqref{eq:mean} that the Melnikov function is given by
\begin{equation}\label{eq:meanRepeat}
 M(s)=4\pi s \frac{1}{2\pi}\int_0^{2\pi}
 \frac{U(\sqrt{2s} e^{i \theta})}
      {V(\sqrt{2s} e^{i \theta})}\,d\theta.
\end{equation}
Choose the speed factor $V=V_0$ given by
\[
 V_0(x,y)=|z-a(s)|^2,\qquad
 a(s)=\tfrac14\bigl(1/k+\ii T_m(s-2)\bigr),
\]
where $T_m$ denotes the Chebyshev polynomial satisfying $T_m(\cos\alpha)=\cos(m\alpha)$. We now restrict to the annulus $1\le s = H(x,y) \le3$.
Since $|T_m(s-2)|\le1$ there, we have $|a(s)|<1<\sqrt{2s}$,
so $a(s)$ lies inside the circle $\Gamma_s$. This choice of $V=V_0$ makes the 
Melnikov integral \eqref{eq:mean} into a Poisson integral. More precisely, multiplying $1/V_0$ by the constant
$2s-|a(s)|^2$ on $\Gamma_s$ gives the Poisson kernel at $a(s)$. Hence, applying the Poisson integral formula \cite[Chap.~4, \S6.3, p.~168, Eqs.~(64)--(65)]{Ahlfors}, we obtain,
for any complex polynomial $g$ and $|a|<r$,
\begin{equation}\label{eq:poisson}
\begin{aligned}
 \frac{1}{2\pi}\int_0^{2\pi}
 \Re g(re^{\ii\theta})\,
 \frac{r^2-|a|^2}{|re^{\ii\theta}-a|^2}\,d\theta
 &=
 \Re\left[\frac{1}{2\pi\ii}\oint_{|\zeta|=r}
 \frac{\zeta+a}{\zeta-a}\,\Re g(\zeta)\,
 \frac{d\zeta}{\zeta}\right] \\
 &= \Re g(a).
\end{aligned}
\end{equation}

Taking $g(\zeta)=\zeta^k$, $r=\sqrt{2s}$ and $a=a(s)$ gives the normalized Melnikov integral
\[
M_0(s) = 4\pi s\frac{1}{2\pi}\int_0^{2\pi}
 \frac{U(\sqrt{2s} e^{i \theta})}
      {V_0(\sqrt{2s} e^{i \theta})}\,d\theta = 4\pi s\frac{\Re(a(s)^k)}{2s-|a(s)|^2}.
\]

As $s$ increases from $1$ to $3$, the point $a(s)$ traverses the vertical
segment with endpoints $\frac{1}{4k}\pm \frac{i}{4}$ a total of $m$ times. This vertical segment crosses each of the $k$ lines comprising the zero set
of $\Re(z^k)$.
Indeed, the zero set
of $\Re(z^k)$ consists of $k$ equally spaced lines through the origin, and since $k=4m$, the smallest angle they make with the imaginary axis is
$\pi/(2k)$.  In total, these $m$ traversals produce $km=4m^2$ crossings, so that $\Re \left( a(s)^k \right)$ has $4m^2$ zeros on the interval $(1,3)$. 
The Chebyshev polynomial has nonzero derivative at every crossing, and
$2s-|a(s)|^2>0$. Thus, $M_0(s)$ has $km=4m^2$ simple zeros in $(1,3)$.

Finally, in order to make the speed factor $V$ positive on the whole plane, take $V_\eta=V_0+\eta$ with $\eta>0$ and let $M_\eta(s)$ denote the corresponding Melnikov function. Since $V_0$ is bounded away from zero on the compact annulus, $M_\eta \rightarrow M_0$ in $C^1[1,3]$ as $\eta \rightarrow 0$.
Hence, for sufficiently small $\eta>0$, all $4m^2$ simple zeros persist.  Fixing such an $\eta>0$, the system \eqref{eq:system} has as many nested hyperbolic limit cycles for all
sufficiently small $\varepsilon>0$. Both $U$ and $V_\eta$ have degree at most $4m$, so the vector field has degree at most $4m+1$.

The following main result of this paper establishes a lower bound of order \(n^4\) for the Hilbert number \(\mathcal H(n)\) by constructing a single nest of hyperbolic limit cycles.  

\begin{theorem}[Single nest with quartic growth]\label{thm:quartic}
For each $m\ge2$ there is a polynomial vector field of the form
\eqref{eq:system} of total degree at most $12m$ with at least $m^4$
nested hyperbolic limit cycles around its only equilibrium. In particular,
\[
    \HH(n)\ge \lfloor n/12\rfloor^4\quad(n\ge24),\qquad
    \liminf_{n\to\infty}\frac{\HH(n)}{n^4}\ge\frac1{12^4}.
\]
\end{theorem}

This result gives a negative answer to some of the conjectures surrounding the Hilbert number $\cH(n)$. 
Theorem~\ref{thm:quartic} disproves Lloyd's conjecture that
$\HH(n)=O(n^3)$ \cite[p.~198]{Lloyd1988}.\footnote{Landis and Petrovskii
had earlier asserted a cubic upper bound \cite{LP1957}. In 1967 they
acknowledged an error in a lemma used in its proof \cite{LP1967}.}
The fact that the cycles bifurcate from a single period annulus also
rules out the quadratic upper bound suggested for a single nest by
De Maesschalck and Torregrosa \cite[p.~2]{DT}.

Smale asked whether $\HH(n)\le n^q$ for some universal exponent $q$
\cite[Problem~13]{Smale1998}. Our lower bound forces $q\ge4$.
Gasull \cite[p.~1348]{Gasull2024} suggested that $\HH(n)=O(n^4)$ might
hold, noting the difficulty of realizing quadratically many nests with
quadratically many limit cycles in each. Our construction attains the quartic rate in a single nest around the only equilibrium. Thus, if
the proposed upper bound holds, its exponent is sharp even in this setting.

The ovals in the proof of Theorem \ref{thm:quartic} are highly distorted.  
How many limit cycles can bifurcate from a family of concentric
\emph{circular} orbits under a polynomial perturbation? This question was
studied by Gasull, Prohens, and Torregrosa \cite{GPT} and by
P\'erez-Gonz\'alez and Torregrosa in \cite{PGT2014}. The following
theorem provides examples where the Hamiltonian $H = (x^2 + y^2)/2$ has circular energy levels with a lower bound of order $n^3$ for the number of bifurcating limit cycles.

\begin{theorem}[A nest with cubic growth bifurcating from circular ovals]\label{thm:cubic}
For each $m\ge1$ there is a field \eqref{eq:system} of degree at most $8m+3$
with $H=(x^2+y^2)/2$ and $(P,Q)=(x,y)U$ having at least $m^3$ nested
hyperbolic limit cycles.
\end{theorem}

\paragraph{Proof ideas.}
In Example~2 the sign of the Melnikov integral is, via the Poisson
integral formula, the sign of the harmonic polynomial $\Re(z^k)$ at
a point $a(s)$ prescribed explicitly for each energy $s$. In the proofs of both Theorems \ref{thm:quartic} and \ref{thm:cubic}, we start with a similar idea using the weighted argument principle to arrange that the
Melnikov integral at selected energies has the sign of a harmonic
polynomial $\Re g$ evaluated at a point $a(h)$ in the unit disk. But instead of writing an explicit description for $a(h)$, we prescribe $a(h)$ implicitly as a zero of a polynomial
$F(\zeta,h)=F_0(\zeta)+hF_1(\zeta)$ constructed using a Blaschke product of
degree $D$.  We choose $F$ so that the principal argument of $1-a(h)$
traverses $[-\pi/4,\pi/4]$ at least $D$ times as $h$ varies over
an interval $I$.  

Take $g(\zeta)=(e^{\ii\pi/4}(1-\zeta))^{2k}$ and write
$\phi(h)=\arg(1-a(h))$. Each time $\phi(h)$ traverses
$[-\pi/4,\pi/4]$, the phase $2k(\phi(h)+\pi/4)$ traverses the interval $[0,k\pi]$, giving
at least $k$ changes in sign of $\Re g(a(h))$.
Thus, a single traversal of
$I$ by $h$ gives at least $Dk$ sign changes.
Applying this naively, simply taking $D=k=m$, again
gives a quadratic bound as in Example~2. It is the affine linear dependence of $F(\zeta,h)$ on $h$ that allows for further gains in the limit cycle count.  To prove the cubic bound on circles
(Theorem~\ref{thm:cubic}), we take $h$ to be a rescaled Chebyshev polynomial of degree $m$ in the energy. This increases the overall degree only linearly and, since it leads to $h$ traversing $I$ a total of
$m$ times, it produces at least $m^3$ changes in sign of the Melnikov function.

For the quartic bound (Theorem~\ref{thm:quartic}), we take $D=k=m^2$. A single traversal of $I$ by $h$ then
gives at least $m^4$ sign changes. The problem is then to realize these signs in a polynomial
vector field of degree $O(m)$. 
We choose $H$ so that its energy ovals are the images of concentric
circles under the polynomial shear $(u,v)\mapsto(x,y)=(u,u^m+\delta v)$.
On the sheared annulus we prescribe the speed factor $V$ and the
perturbation so that, when pulled back to the corresponding circle,
the normalized Melnikov integral agrees with the angular mean
constructed above and hence has value $\Re g(a(h))$.
On the chosen annulus
$y=u^m+O(\delta)$, so, for example, $y^m$ approximates $u^{m^2}$.
Replacing powers of $u^m$ by powers of $y$ gives a vector field of degree $O(m)$ whose Melnikov integral retains all $m^4$ changes in sign, yielding $m^4$ nested hyperbolic limit cycles.


\subsection*{Acknowledgments and statement on the use of artificial intelligence}
The author acknowledges support from the Simons Foundation
(grant 712397) and also thanks OpenAI for providing access to its models
through the ChatGPT for Academic Researchers program.

The author used GPT-6 and later GPT-6.2 (Astra) to explore examples, locate references, and aid in developing and checking mathematical arguments. The models also assisted in drafting and revising the
exposition. The author checked all mathematical arguments, rewrote the
proofs in their final form, and takes responsibility for the mathematical
claims and their presentation.

\section{Preliminaries}\label{sec:prelim}
The weighted argument principle gives the angular average below as a point
evaluation.
We mention in passing that, by \eqref{eq:poisson}, its value is the same as the Poisson integral of $\Re g$ with the pole of the Poisson kernel located at the zero $a$ of $F$.

\begin{lemma}[Weighted argument principle]\label{lem:weighted}
Let $F$ and $g$ be complex polynomials. Suppose $F$ has exactly one zero
$a$ in the open unit disk.  Assume this zero is simple and $F$ has no
zeros on the unit circle. Writing $\zeta=e^{\ii\theta}$, we have
\begin{equation}\label{eq:argument}
 \frac{1}{2\pi}\int_0^{2\pi}
 \frac{\Re\!\left[\zeta g(\zeta)F'(\zeta)\overline{F(\zeta)}\right]}
      {|F(\zeta)|^2}\,d\theta
 =\Re g(a).
\end{equation}
\end{lemma}
\begin{proof}
This is the real part of the identity $$\frac{1}{2\pi i}\oint_{|\zeta|=1}
g(\zeta) \frac{F'(\zeta)}{F(\zeta)}\,d\zeta = g(a),$$
which is a special case (namely, where $F$ has no poles and a single zero inside the contour) of the weighted argument principle \cite[Chap.~4, \S5.2, p.~153, Eq.~(49)]{Ahlfors}.
\end{proof}

\begin{lemma}[An affine pencil with a snaking zero]\label{lem:pencil}
For each integer $D\ge1$ there exist complex polynomials $F_0,F_1$,
both of degree $D+1$, and numbers $0<h_0<\cdots<h_D<1$ with the
following properties. For every $-1<h<1$, the polynomial
\[
   F(\zeta,h)=F_0(\zeta)+hF_1(\zeta)
\]
has exactly one zero $a(h)$ in the open unit disk.  This zero is simple and there are no zeros on the unit circle. As $h$ runs from
$h_j$ to $h_{j+1}$, the principal argument $\arg(1-a(h))$
traverses the entire interval $[-\pi/4,\pi/4]$ (in alternating directions).
\end{lemma}

\begin{proof}
Fix $0<q<1$, to be chosen small, and place the zeros of a finite
Blaschke product at the points $\alpha_\ell=1-q^\ell$,
$\ell = 1,2,...,D$. Write
\[
   B(\zeta)=\frac{P(\zeta)}{Q(\zeta)}
   =\prod_{\ell=1}^{D}\frac{\zeta-\alpha_\ell}{1-\alpha_\ell\zeta},
\]
where $P$ and $Q$ are the products of the displayed numerators and
denominators, respectively. Define
\begin{equation}\label{eq:Gblaschke}
   F(\zeta,h)=(\zeta-h)Q(\zeta)
            +\frac{i}{2}(1-h\zeta)P(\zeta).
\end{equation}
Writing this in the form $F(\zeta,h) = F_0(\zeta) + h F_1(\zeta)$, we see that $F_0,F_1$ each have degree $D+1$.

On the unit circle we have $|P(\zeta)|=|Q(\zeta)|$ and
$|\zeta-h|=|1-h\zeta|$. Hence the second term in \eqref{eq:Gblaschke}
has half the modulus of the first. Since $Q$ has no zero in the closed
disk, Rouch\'e's theorem gives exactly one zero $a(h)$, counted
with multiplicity, in the unit disk (and there are no boundary zeros). Since
$a(h)$, being a simple zero, depends analytically on $h$ and we have $\Re(1-a(h))>0$, the principal argument $\phi(h) = \arg(1-a(h))$ is continuous.

The zero meets the real diameter precisely at the prescribed points:
$a(\alpha_\ell)=\alpha_\ell$, and conversely, if $a(h)$ is real,
the real and imaginary parts of \eqref{eq:Gblaschke} give
$a(h)=h$ and $P(h)=0$. To estimate how far the phase swings between
these crossings, set
\[
   v(h)=\frac{a(h)-h}{1-ha(h)}=-\frac{i}{2}B(a(h)).
\]
Since $|v(h)|\le 1/2$, solving for $1-a(h)$ gives
\begin{equation}\label{eq:size}
   \frac{1-a(h)}{1-h}=\frac{1-v(h)}{1+hv(h)},\qquad
   \frac{1-h}{3}\le |1-a(h)|\le 3(1-h).
\end{equation}

Take $h_j=1-q^{j+1/2}$ for $0\le j\le D$. At $h=h_j$ the estimate
\eqref{eq:size} gives $|1-a(h_j)|\asymp q^{j+1/2}$. To evaluate the
$\ell$th Blaschke factor there, write $x=1-a(h_j)$ and
$d_\ell=1-\alpha_\ell=q^\ell$. Then
\[
   \frac{a(h_j)-\alpha_\ell}{1-\alpha_\ell a(h_j)}
   =\frac{d_\ell-x}{d_\ell+\alpha_\ell x}.
\]
As $q\downarrow0$ with $D$ fixed, $|x|/d_\ell\to0$ for $\ell\le j$,
whereas $d_\ell/|x|\to0$ for $\ell>j$. Thus the first $j$ factors
tend to $+1$ and the remaining factors tend to $-1$.

Writing $\sigma_j=(-1)^{D-j}$, we obtain $B(a(h_j))\to\sigma_j$.
Since $h_j\to1$, \eqref{eq:size} now gives
\[
   \frac{1-a(h_j)}{1-h_j}
   \longrightarrow
   \frac{1+i\sigma_j/2}{1-i\sigma_j/2}
   =\frac{3+4i\sigma_j}{5}.
\]
The denominator $1-h_j$ is positive, so the argument on the left is
$\phi(h_j)$. The two limiting points have arguments strictly above
$\pi/4$ and strictly below $-\pi/4$, respectively. One sufficiently
small $q$ therefore puts the phases at all successive samples on
opposite sides of $[-\pi/4,\pi/4]$. Continuity gives the claimed
traversals.
\end{proof}

We first keep two degrees independent. The number $D$ comes from the
polynomial defining the moving zero. The integer $k$ determines the
degree of the boundary polynomial sampled at that zero.

\begin{lemma}[Angular averages at a moving zero]\label{lem:angular}
Fix integers $D,k\ge1$. Let $F(\zeta,h)=F_0(\zeta)+hF_1(\zeta)$
and $I=[h_0,h_D]$ be as in Lemma~\ref{lem:pencil}, and let $a(h)$
denote the unique zero of $F(\cdot,h)$ in the unit disk. Let
\[
 g_k(\zeta)=\bigl(e^{\ii\pi/4}(1-\zeta)\bigr)^{2k},\quad
 S(\zeta,h)=\Re\!\left[\zeta g_k(\zeta)F_\zeta(\zeta,h)
                              \overline{F(\zeta,h)}\right].
\]
Then the angular mean
\begin{equation}\label{eq:Aidentity}
 A(h)=\frac{1}{2\pi}\int_0^{2\pi}
       \frac{S(e^{\ii\theta},h)}{|F(e^{\ii\theta},h)|^2}\,d\theta
     =\Re g_k(a(h))
\end{equation}
changes sign at least $Dk$ times as $h$ runs through $I$.
On the unit circle, $F$ and $S$ have Fourier degrees at most $D+1$
and $D+2k+1$, respectively. Their degrees in $h$ are at most one
and two, respectively.
\end{lemma}

\begin{proof}
The identity \eqref{eq:Aidentity} follows from Lemma~\ref{lem:weighted}. Writing
$\phi(h)=\arg(1-a(h))$, we have
\[
 A(h)=|1-a(h)|^{2k}\cos\bigl(2k(\phi(h)+\pi/4)\bigr).
\]
On each interval $[h_j,h_{j+1}]$, Lemma~\ref{lem:pencil} gives a
traversal of $[-\pi/4,\pi/4]$ by $\phi(h)$, so the phase
$2k(\phi(h)+\pi/4)$ traverses the interval $[0,k\pi]$. Since this interval spans $k$ half-periods of the cosine and
$|1-a(h)|>0$, $A$ changes sign at least $k$ times on each of the
$D$ intervals $[h_j,h_{j+1}]$, hence at least $Dk$ times on $I$.

The powers of $\zeta$ in $\zeta g_k F_\zeta$ lie between $1$ and
$D+2k+1$. On the unit circle, multiplication by $\overline F$ lowers
these exponents by at most $D+1$, so taking the real part gives
Fourier degree at most $D+2k+1$. Finally, $F$ is affine linear in
$h$, and $S$ has degree at most two in $h$ since it contains one
factor each of $F_\zeta$ and $\overline F$.
\end{proof}

On the graph $y=x^m$, the monomial $x^{mq+p}$ can be written as
$x^p y^q$, of total degree $p+q$. Olver and Xu used the relation
$y=x^2$ to construct polynomial bases on the parabola
\cite[Sec.~4]{OX}, and Fasondini, Olver, and Xu studied the corresponding
degree reduction on general polynomial graphs in \cite[Sec.~3.2]{FOX}.
The following lemma uses the same monomial substitution to give low-degree approximations of
trigonometric polynomials on sheared circles near the graph $y=x^m$.
More precisely, the shearing map $\Phi_\delta\colon (u,v)\mapsto(x,y)=(u,u^m+\delta v)$
sends each circle $u^2+v^2=r^2$ to an oval satisfying
$|y-x^m|\le\delta r$. For $r$ close to $1$ and $\delta$ small, the monomial substitution gives an approximation of the
trigonometric polynomial in the polar angle $\theta$ of the $(u,v)$-plane
by a polynomial of low total degree in $(x,y)$ evaluated along the
sheared oval.

\begin{lemma}[Polynomial approximation on sheared circles]\label{lem:lift}
Fix an integer $m\ge2$ and a compact interval $I\subset\R$. Let
$G(\theta,h)$ be a trigonometric polynomial of Fourier degree at most $J$
whose coefficients are polynomials in $h$ of degree at most $b$. Write
\[
    \Phi_\delta(u,v)=(u,u^m+\delta v).
\]
For each $0<\delta\le1$ there is a polynomial $G^\sharp_\delta(x,y,h)$
such that
\[
   \deg_{x,y}G^\sharp_\delta\le \lfloor J/m\rfloor+2m-1,
   \qquad \deg_h G^\sharp_\delta\le b,
\]
and, for $1/2\le r\le3/2$,
\[
 \sup_{\theta\in[0,2\pi],\,h\in I}
 \left|G^\sharp_\delta\bigl(\Phi_\delta(r\cos\theta,r\sin\theta),h\bigr)
              -G(\theta,h)\right|
 \le C\bigl(\delta+|r-1|\bigr),
\]
where $C$ is a constant independent of $\delta$ and $r$. If $G$ is real-valued,
$G^\sharp_\delta$ may be taken real.
\end{lemma}

\begin{proof}
On the unit circle, the Chebyshev identities give
\[
 G(\theta,h)=A(\cos\theta,h)+\sin\theta\,B(\cos\theta,h),
\]
where $A$ and $B$ have degree at most $J$ and $J-1$, respectively,
in their first variable. In both polynomials replace each power
$u^{mq+p}$ by $y^q x^p$, where $0\le p<m$, and replace the factor
$\sin\theta$ multiplying $B$ by $(y-x^m)/\delta$. This defines
$G^\sharp_\delta$. 

Each monomial $y^q x^p$ has degree at most $\lfloor J/m\rfloor+m-1$.
Since $(y-x^m)/\delta$ has degree $m$ in $(x,y)$, it follows that
\[
 \deg_{x,y}G^\sharp_\delta\le \lfloor J/m\rfloor+2m-1.
\]
The degree in $h$ is unchanged by the above replacements, so we have $\deg_h G^\sharp_\delta\le b$.

Under the map $\Phi_\delta$, the factor $(y-x^m)/\delta$ equals $v$ exactly,
and $y^q x^p=(u^m+\delta v)^q u^p=u^{mq+p}+O(\delta)$ uniformly
for bounded $u,v$. Thus the pullback of $G^\sharp_\delta$ differs
from $A(u,h)+vB(u,h)$ by $O(\delta)$ uniformly for $h\in I$ and
$u^2+v^2\le(3/2)^2$. Evaluating the latter polynomial at
$(u,v)=r(\cos\theta,\sin\theta)$ instead of
$(\cos\theta,\sin\theta)$ changes its value by $O(|r-1|)$.
\end{proof}

\section{Proof of the quartic lower bound}\label{sec:shear}

The proof will be carried out in three steps.
First, we use Lemma~\ref{lem:angular} to construct a preliminary family of angular
means $A(h)$ with at least $m^4$ sign changes as $h$ varies. Next, we
assign a circle to each $h$ and transport its prescribed angular speed
and radial perturbation by the shearing map, so that the 
normalized Melnikov integral on the resulting oval equals $A(h)$ exactly. Finally,
we use the proximity of these ovals to the graph $y=x^m$ and
Lemma~\ref{lem:lift} to approximate the angular data by polynomials
of degree $O(m)$ in $(x,y)$. The approximation preserves the changes in sign of the Melnikov integral and gives at least $m^4$ zeros leading to at least
$m^4$ nested limit cycles.

\begin{proof}[Proof of Theorem~\ref{thm:quartic}]
\emph{Step 1. Working backwards, write down an angular mean with $m^4$ sign changes, and then realize it as a Melnikov integral.}

Fix $m\ge2$ and take $D=k=m^2$ in Lemma~\ref{lem:angular}. Write
$F(\theta,h)$ and $S(\theta,h)$ for the values of $F$ and $S$ at
$\zeta=e^{\ii\theta}$. By \eqref{eq:Aidentity},
\begin{equation}\label{eq:Ah}
 A(h)=\frac{1}{2\pi}\int_0^{2\pi}
       \frac{S(\theta,h)}{|F(\theta,h)|^2}\,d\theta
     =\Re g_k(a(h)).
\end{equation}
As $h$ runs once through $I$, the phase $\arg(1-a(h))$ traverses
$[-\pi/4,\pi/4]$ at least $m^2$ times, and each traversal gives at least
$m^2$ sign changes of $\Re g_k(a(h))$. Fix $m^4$ subintervals of $I$
with disjoint interiors on each of which $A$ has opposite signs at the endpoints.

In the $(u,v)$-plane write $(u,v)=r(\cos\theta,\sin\theta)$ and assign
to each $h\in I$ the circle of radius $r_h=\sqrt{1+\tau h}$. For
$\tau>0$ small these circles form a thin annulus near $r=1$. On this annulus set $h=(r^2-1)/\tau$ and consider the ODE system
\[
  (\dot u,\dot v)
    = |F(\theta,h)|^2(-v,u)+\varepsilon S(\theta,h)(u,v).
\]
By \eqref{eq:mean}, the normalized Melnikov
function on the circle of radius $r_h$ is the angular mean $A(h)$ given in \eqref{eq:Ah}.

\smallskip\noindent\emph{Step 2. Transplant the integral to the sheared ovals.}

Consider the shearing map $\Phi_\delta(u,v)=(x,y)=(u,u^m+\delta v)$,
which sends each circle $u^2+v^2=r^2$ to an oval in the $xy$-plane
lying within vertical distance $\delta r$ of the graph $y=x^m$.

We choose $H$ to have the sheared ovals as its energy levels. We transport the angular speed and push forward the radial perturbation under $\Phi_\delta$, so that the normalized Melnikov integral on the
oval labeled by $h$ is again $A(h)$.

Choose the Hamiltonian
\begin{equation}\label{eq:shear}
 H(x,y)=\frac{\delta}{2}
        \left(x^2+\frac{(y-x^m)^2}{\delta^2}\right),\qquad \delta>0.
\end{equation}
Then $H\circ\Phi_\delta=\delta r^2/2$, so
$\gamma_h(\theta)=\Phi_\delta(r_h\cos\theta,r_h\sin\theta)$
parametrizes the oval of energy $s(h)=\delta(1+\tau h)/2$.
Let $R(x,y)=\bigl(x,y+(m-1)x^m\bigr)$. 

With this choice of the factor
$\delta$ in $H$, the differential of $\Phi_\delta$ at $(u,v)$ satisfies
\begin{equation}\label{eq:physical}
 D\Phi_\delta\binom{-v}{u}=(-H_y,H_x)\circ\Phi_\delta,\qquad
 D\Phi_\delta\binom{u}{v}=R\circ\Phi_\delta .
\end{equation}

Thus, the system on the circular annulus pushes forward to
\[
  (\dot x,\dot y)
    = V_0(-H_y,H_x)+\varepsilon U_0 R,
\]
where the speed $V_0$ and perturbation coefficient $U_0$ on the
sheared annulus are given by
\[
  V_0(\gamma_h(\theta))=|F(\theta,h)|^2,\qquad
  U_0(\gamma_h(\theta))=S(\theta,h).
\]

For $V>0$ and $(P,Q)=UR$, applying the circular mean formula
\eqref{eq:mean} to the pullback under $\Phi_\delta$ gives
\begin{equation}\label{eq:pullback-mean}
 \frac{M(s(h))}{4\pi s(h)}
   =\frac{1}{2\pi}\int_0^{2\pi}
      \frac{U(\gamma_h(\theta))}{V(\gamma_h(\theta))}\,d\theta .
\end{equation}

For $V=V_0$ and $U=U_0$, the right-hand side of \eqref{eq:pullback-mean}
is precisely $A(h)$ from Step~1.

\smallskip\noindent\emph{Step 3. Realize the sign changes with low-degree polynomials.}

We keep the Hamiltonian $H$ and the perturbation direction $R$ from
Step~2 and replace the coefficients $V_0$ and $U_0$ by polynomials in
$(x,y)$. Apply Lemma~\ref{lem:lift} to $F(\theta,h)$ and $S(\theta,h)$,
treating $h$ as an independent parameter. In the resulting polynomials
substitute
\[
   h=\frac{2H(x,y)/\delta-1}{\tau},
\]
and denote the planar polynomials by $F^\sharp$ and $S^\sharp$. On the oval $\gamma_h$ this substitution recovers $h$
exactly. Since $r_h=1+O(\tau)$ uniformly on $I$, the approximation
lemma gives
\begin{equation}\label{eq:Gsharp}
G^\sharp(\gamma_h(\theta))=G(\theta,h)+O(\delta)+O(\tau),   \quad G=F,S,
\end{equation}
uniformly in $\theta$ and $h$.

Take $V=|F^\sharp|^2+\eta$ with $\eta>0$, so that the speed is
positive on the whole plane. Let $A^\sharp(h)$ denote the right-hand
side of \eqref{eq:pullback-mean} with this $V$ and $U=S^\sharp$.
Since $|F|$ has a positive minimum on $[0,2\pi]\times I$, the estimate \eqref{eq:Gsharp} and \eqref{eq:Ah} give
\[
    A^\sharp(h)=A(h)+O(\delta)+O(\tau)+O(\eta)
\]
uniformly on $I$. Let $\mu>0$ be the smallest value of $|A(h)|$ at
the endpoints chosen in Step~1. Fix $\delta,\tau,\eta>0$ small enough
that $|A^\sharp(h)-A(h)|<\mu/2$ on $I$.

To obtain simple zeros, choose by Sard's theorem a regular value $c$
of the smooth function $A^\sharp$ with $|c|<\mu/2$. Set
$U=S^\sharp-cV$ and $(P,Q)=UR$. This subtracts $c$ from the integrand
in \eqref{eq:pullback-mean}, giving
\[
    \frac{M(s(h))}{4\pi s(h)}=A^\sharp(h)-c .
\]
The right-hand side has the same signs as $A$ at the chosen endpoints,
and each of its zeros is simple. Since $s(h)>0$ and
$s'(h)=\delta\tau/2>0$, each of the $m^4$ intervals gives a simple
zero of $M$ in the energy coordinate. By \eqref{eq:melnikov}, for all
sufficiently small $\varepsilon>0$ there is a hyperbolic limit cycle
near each corresponding oval. 

Finally, by Lemma~\ref{lem:angular}, the Fourier degrees of $F$ and
$S$ are at most $m^2+1$ and $3m^2+1$, respectively, and their
degrees in $h$ are at most one and two. The polynomial substituted
for $h$ has degree $2m$, so Lemma~\ref{lem:lift} gives
\[
  \deg F^\sharp\le (3m-1)+2m=5m-1,\qquad
  \deg S^\sharp\le (5m-1)+4m=9m-1 .
\]
Hence $\deg U,\deg V\le 10m-2$. Since $\deg\nabla H\le 2m-1$
and $\deg R=m$, the vector field has total degree at most $12m-3$.
Taking $m=\lfloor n/12\rfloor$ for $n\ge24$ gives the asserted
bounds for $\HH(n)$.
\end{proof}

\section{A cubic nest bifurcating from circular ovals}

To construct a cubic nest of limit cycles bifurcating from circular ovals,
we apply Lemmas~\ref{lem:weighted} and~\ref{lem:pencil}, without
the shearing map. We then replace the parameter $h$ in the pencil by a suitably rescaled Chebyshev polynomial of degree $m$. This increases the
number of traversals of the moving zero's path by a multiplicative factor $m$. Meanwhile, since the pencil
is affine linear in $h$, the substitution only increases the total degree by an additive $O(m)$.

\begin{proof}[Proof of Theorem~\ref{thm:cubic}]
Take $H=(x^2+y^2)/2$, write $s=H(x,y)$ and $z=x+\ii y$, and let
$F(z,h)$, $a(h)$, and $I=[h_0,h_m]$ be as in Lemma~\ref{lem:pencil}
with $D=m$. We restrict attention to a thin annulus with radii near unity (i.e., the energy $s = r^2/2$ stays in a small interval about $s=1/2$).  This is to ensure that each
integration circle encloses precisely the zero selected by
Lemma~\ref{lem:pencil}. By compactness, the unit circle has an annular neighborhood
on which $F(\cdot,h)$ is nonzero for every $h\in I$. Choose $0<\tau<1$
so that the annulus $1-\tau\le |z|^2\le 1+\tau$ lies in this
neighborhood. Then for every $h\in I$ and
$r\in[\sqrt{1-\tau},\sqrt{1+\tau}]$, the circle $|z|=r$ encloses
exactly the zero $a(h)$.

Let
\begin{equation}\label{eq:gdefn}
 g(z)=\bigl(e^{\ii\pi/4}(1-z)\bigr)^{2m}.
\end{equation}
Choose the speed factor $V=V_0$ and the scalar factor $U=U_0$ in
the perturbation to be
\begin{equation}
 V_0(z,h)=|F(z,h)|^2,\quad
 U_0(z,h)=\Re\!\left[z g(z)F_\zeta(z,h)\overline{F(z,h)}\right],
\end{equation}
so that their quotient is
\[
 \frac{U_0(z,h)}{V_0(z,h)}
 =\Re\!\left[z g(z)\frac{F_\zeta(z,h)}{F(z,h)}\right].
\]
For $1-\tau\le 2s\le 1+\tau$, the polynomial
$\zeta\mapsto F(\sqrt{2s}\,\zeta,h)$ has a unique zero in the unit
disk, namely $a(h)/\sqrt{2s}$. Applying Lemma~\ref{lem:weighted}
to this polynomial and $\zeta\mapsto g(\sqrt{2s}\,\zeta)$ gives the Melnikov function (neglecting the factor $4\pi s$ that is free of zeros in the annulus) as a point evaluation of the real part of $g$ at $a(h)$
\[
 \frac{1}{2\pi}\int_0^{2\pi}
 \frac{U_0(\sqrt{2s}\,e^{\ii\theta},h)}
      {V_0(\sqrt{2s}\,e^{\ii\theta},h)}\,d\theta
 =\Re g(a(h)).
\]

Writing $1-a(h)=|1-a(h)|e^{\ii\phi(h)}$, where
$\phi(h)=\arg(1-a(h))$, we obtain
\[
 \Re g(a(h))
 =|1-a(h)|^{2m}\cos\bigl(2m(\phi(h)+\pi/4)\bigr).
\]

On each interval $[h_j,h_{j+1}]$, Lemma~\ref{lem:pencil} gives a
traversal of $[-\pi/4,\pi/4]$ by $\phi(h)$, and hence the phase
$2m(\phi(h)+\pi/4)$ traverses $[0,m\pi]$ in one direction or the
other.  Since this interval spans $m$ half-periods of the cosine, 
$\Re g(a(h))$ changes sign at least $m$ times on each
$[h_j,h_{j+1}]$ and hence at least $m^2$ times on $I$.

Now we exploit the affine dependence on $h$ in order to replay this movie $m$ times. Let $\alpha$ and
$\beta$ be the midpoint and half-length of $I$, respectively, and put
\[
 h(s)=\alpha+\beta T_m\!\left(\frac{2s-1}{\tau}\right).
\]
As $2s$ increases from $1-\tau$ to $1+\tau$, the polynomial $h(s)$
makes $m$ monotone traversals of $I$.

Substituting $h=h(s)$ in $U_0$ and $V_0$,
we therefore obtain a Melnikov function with at least $m^3$ sign changes. Choose $m^3$ energy intervals with
disjoint interiors on each of which $\Re g(a(h(s)))$ has opposite signs at the endpoints.

To make the speed positive on the whole plane, put $V_\eta=V_0+\eta$
and let $A_\eta(s)$ denote the angular mean of $U_0/V_\eta$ on the
circle of energy $s$. Since $V_0$ is bounded away from zero on the
compact annulus, $A_\eta\to A_0$ uniformly on the energy interval as
$\eta\rightarrow 0$. Fix $\eta>0$ small enough to preserve the sign at each endpoint and set $V=V_\eta$.

To obtain simple zeros, take $U=U_0+bV$. This adds the constant $b$
to the angular mean, so for $(P,Q)=(x,y)U$, equation~\eqref{eq:mean}
gives
\[
 M(s)=4\pi s\bigl(A_\eta(s)+b\bigr).
\]
By Sard's theorem we may choose $-b$ to be a regular value of $A_\eta$
sufficiently close to zero that $A_\eta+b$ preserves the sign at each endpoint. Each of the $m^3$ intervals then contains a simple zero of $M$.
By \eqref{eq:melnikov}, for all sufficiently small $\varepsilon>0$
there is a hyperbolic limit cycle near each corresponding circle.
These limit cycles are nested, since they lie in disjoint annular
neighborhoods of their respective circles and each surrounds the origin.

Finally, $h$ has degree $m$ in $s$. Since $s=r^2/2=(x^2+y^2)/2$,
the composition $h(s)$ has degree $2m$ in $(x,y)$.
Since $F$ is affine linear
in $h$ and has degree at most $m+1$ in $\zeta$, the compositions $F(z,h(s))$ and $F_\zeta(z,h(s))$ have degrees at
most $3m+1$ and $3m$, respectively. Hence $\deg V\le 6m+2$ and
\[
 \deg U_0\le 1+2m+3m+(3m+1)=8m+2.
\]
The same bound holds for $U=U_0+bV$, so the vector field has degree
at most $8m+3$.
\end{proof}

\nocite{GV}
\bibliographystyle{alpha}
\bibliography{quartic}

\bigskip
\noindent
Department of Mathematics and Statistics\\
Florida Atlantic University\\
Boca Raton, FL 33431, USA\\
\textit{Email address:} \texttt{elundber@fau.edu}

\end{document}